\documentclass[10pt,a4paper,reqno]{amsart}
\usepackage[width=152mm,top=24mm,bottom=23mm,headsep=6mm,footskip=11mm]{geometry}
\usepackage{lmodern,amssymb,mathtools,microtype,booktabs,tikz-cd}
\usetikzlibrary{arrows.meta}
\definecolor{diff}{HTML}{B22227}
\definecolor{links}{HTML}{193F67}
\definecolor{plane}{HTML}{116961}
\definecolor{muted}{HTML}{4A5C6D}

\newcommand{\ev}{\operatorname{ev}}
\newcommand{\Power}{\mathcal P}
\newcommand{\Obs}{\mathfrak o}
\newcommand{\CF}{\mathcal F}
\newcommand{\lay}{\mathcal C}
\newcommand{\pairs}{\Lambda}

\newcommand{\perm}[1]{[\word{#1}]}
\newcommand{\algtop}[2]{\href{https://rezk.web.illinois.edu/algtop-l/archives2007-2023/2022q1/#1.html}{#2}}
\tikzset{flow/.style={-{Stealth[length=4.2pt,width=3.4pt]},line width=.52pt,draw=links},
 stage/.style={flow,draw=plane}}
\usepackage[unicode,colorlinks,allcolors=links,bookmarksnumbered=true]{hyperref}
\hypersetup{pdftitle={A counterexample to Barratt's conjecture},
  pdfauthor={Vasily Ionin, Artem Kuzminskiy, Roman Mikhailov, Artem Semidetnov},
  pdfsubject={An element of order sixteen in dimension 102}}
\newtheorem*{theorem}{Theorem}
\newtheorem{lemma}{Lemma}
\newtheorem{prop}[lemma]{Proposition}
\newtheorem*{claim}{Claim}
\theoremstyle{remark}
\newtheorem*{remark}{Remark}
\theoremstyle{plain}
\newcommand{\F}{\mathbb F_2}
\newcommand{\Z}{\mathbb Z}
\newcommand{\A}{\mathcal A}
\newcommand{\RP}{\mathbb R\mathrm P}
\newcommand{\HP}{\mathbb H\mathrm P}
\newcommand{\SQ}{\mathrm{Sq}}
\newcommand{\D}{\mathcal D_2}
\newcommand{\sm}{\wedge}
\newcommand{\cof}{\operatorname{cofib}}
\newcommand{\fib}{\operatorname{fib}}
\newcommand{\Ext}{\operatorname{Ext}}
\newcommand{\ord}{\operatorname{ord}}
\newcommand{\id}{\mathrm{id}}
\newcommand{\pt}{\pi^T}
\newcommand{\word}[1]{\mathsf{#1}}

\newcommand{\tr}{\operatorname{tr}}

\title[A counterexample to Barratt's conjecture]{A counterexample to Barratt's conjecture}
\author[V.~Ionin]{Vasily~Ionin}
\author[A.~Kuzminskiy]{Artem~Kuzminskiy}
\author[R.~Mikhailov]{Roman~Mikhailov}
\author[A.~Semidetnov]{Artem~Semidetnov}
\AddToHook{cmd/@setsubjclass/before}{\small}
\begin{document}
\begin{abstract}
Let $X=P^{21}(4)\sm\HP^2$ be the smash product of the mod-four
Moore space and the quaternionic projective plane. We prove that
$\id_X$ has order four and that $\pi_{102}X$ has exponent sixteen,
contradicting Barratt's conjecture.
\end{abstract}
\maketitle
\enlargethispage{1.25\baselineskip}
\vspace{-1.2\baselineskip}

\section*{Introduction}
Every suspension $\Sigma Z$ is a co-$H$-space via the pinch map
$\Sigma Z\to\Sigma Z\vee\Sigma Z$. For any based space $Y$, this map
induces addition on the set $[\Sigma Z,Y]$ of based homotopy classes.

Let $X=\Sigma Z$ and suppose that $\id_X$ has order $p^r$ under
suspension addition. If $u\colon S^j\to X$ is the suspension of some
map $S^{j-1}\to Z$, then $u$ respects the pinch maps and hence
\[
             p^r u=(p^r\id_X)\circ u=0.
\]
For an arbitrary $u$, the first equality need not hold. In 1960
Barratt \cite{Barratt} obtained bounds on the orders of elements of
$\pi_j X$ that depend on $j$. For double suspensions he asked
whether a uniform bound exists \cite[p.~1]{CMN}.

Cohen, Moore and Neisendorfer stated the following conjecture in
their report for the 1978 Aarhus symposium \cite[\S5(d)]{CMN}.

\smallskip
\noindent\textsc{Barratt's conjecture.}
\emph{Let $X=\Sigma^2 Z$ with $Z$ connected. If $\id_X$ has order
$p^r$ under suspension addition, then $p^{r+1}\pi_j X=0$ for every $j$.}
\smallskip

More generally, for a map $f\colon\Sigma^2 Z\to Y$ of order $p^r$,
the conjecture asserts that $p^{r+1}$ annihilates the image of
$f_*$ on homotopy groups. The strong form asserts that the composite
of $\Omega^2 f$ with the $p^{r+1}$-st power map on $\Omega^2 Y$
is nullhomotopic \cite[p.~2232]{GW}. For $f=\id_X$, this requires
the $p^{r+1}$-st power map on $\Omega^2 X$ to be nullhomotopic.
Jie Wu described Cohen's approach to this form of the conjecture
on \textsc{Algtop-L} in January 2022 \cite{Wu}.
See also \cite{CMW}, which develops Cohen's combinatorial program
in the case of Moore spaces.

Write $P^k(m)=S^{k-1}\cup_{m} e^k$. According to Paul Selick
\cite[\S2]{Selick}, Cohen, Moore and Neisendorfer began working
together at the Institute for Advanced Study in the autumn of 1976.
Their initial goal was to prove Barratt's conjecture for
$P^k(p^r)$ at odd primes. For $p\ge5$ and $k\ge5$ they found
infinitely many elements of order $p^{r+1}$ \cite[p.~1]{CMN}.
Neisendorfer proved the upper bound~\cite{Neis}.

Cohen later came to doubt the general conjecture but still expected
it to hold for the smash product of a Moore space with any connected
space \cite{List,Selick}.
We show that Barratt's conjecture fails even for this class of spaces.

For a suspension $X$, let $\ord(\id_X)$ denote the order of the
identity map in the group $[X,X]$. For an abelian group $G$, let
$\exp G$ denote its exponent.

\begin{theorem}
The double suspension $X=P^{21}(4)\sm\HP^2$ satisfies
\[
             \ord(\id_X)=4,\qquad \exp\pi_{102}X=16.
\]
\end{theorem}

We construct $x\in\pi_{102}X$ from a fourfold Samelson product.
If $8x=0$, a James--Hopf map and a transfer give a class in
filtration zero that must survive to $E_3$ in the Adams spectral
sequence of an extended square. We show that its $d_2$ is nonzero.
In \S\ref{program}, we show how our result fits into Cohen's program
for tackling Barratt's conjecture.

\begin{remark}
Our counterexample is not minimal. We can show that Barratt's
conjecture fails for many spaces of the form $P^k(4)\sm\HP^2$.
We chose $k=21$ because this is the case for which we found
the shortest proof.
\end{remark}

\subsection*{Formal verification}
The main theorem has been formally verified in Lean~4. The accompanying
GitHub repository~\cite{GitHub} contains the formalization and detailed
commentary on the calculations.

\subsection*{AI use statement}
We used AI tools to help identify the counterexample and draft the manuscript.

\clearpage
\section{A class in dimension 102}\label{classsec}
Let $Z=P^{19}(4)\sm\HP^2$, so that $X=\Sigma^2 Z$.
Put $A=\Sigma^{19}\HP^2$ and consider the cofibration
$A\xrightarrow{4}A\xrightarrow{j}\Sigma Z\xrightarrow{q}\Sigma A$.
We write $S$ for the sphere spectrum and $V^k$ for
the $k$-fold smash power of $V$. We omit $\Sigma^\infty$ in stable
formulas.
With $\nu$ the stable quaternionic Hopf map, we have
\[
 C=S\cup_\nu e^4,\qquad D=S/4,\qquad
 A\simeq_{\rm st}\Sigma^{23}C,\qquad \Sigma Z\simeq_{\rm st}\Sigma^{23}(D\sm C).
\]

The four generators of $\widetilde H_*(\Sigma Z;\F)$, indexed by degree,
are related as follows.
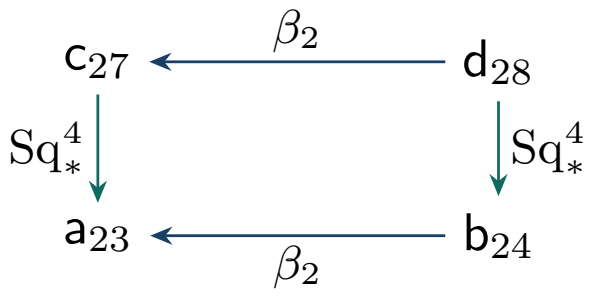
\[
\begin{tikzpicture}[x=1cm,y=1cm, every node/.style={inner sep=3pt}]
\node (a) at (0,0) {$\word a_{23}$};
\node (b) at (2.65,0) {$\word b_{24}$};
\node (c) at (0,1.15) {$\word c_{27}$};
\node (d) at (2.65,1.15) {$\word d_{28}$};
\draw[flow] (b) -- node[midway,below,inner sep=1.6pt] {\small$\beta_2$} (a);
\draw[flow] (d) -- node[midway,above,inner sep=1.6pt] {\small$\beta_2$} (c);
\draw[stage] (c) -- node[midway,left,inner sep=2pt] {\small$\SQ^4_*$} (a);
\draw[stage] (d) -- node[midway,right,inner sep=2pt] {\small$\SQ^4_*$} (b);
\end{tikzpicture}
\]
The horizontal arrows represent the second Bockstein on the Moore
factor, and the vertical arrows are dual to $\SQ^4$ on $\HP^2$.
Outside the diagram we drop the indices, identify $\widetilde H_*A$ with
$\F\{\word a,\word c\}$ via $j$, and write words for tensors, as in
$H_*(J(\Sigma Z))\cong\operatorname{Tens}(\widetilde H_*(\Sigma Z))$.

To prove $4\id_D=0$, take cellular maps $D\xrightarrow{\rho}S/2
\xrightarrow{\iota}D$ of degrees $(1,2)$ and $(2,1)$ on the bottom
and top cells. The maps $\iota\rho-2\id_D$ and $2\id_{S/2}$
factor through the respective top cells by classes in $\pi_1D$
and $\pi_1(S/2)$. Both groups have order two, and
$\iota_*\colon\pi_1(S/2)\to\pi_1D$ is zero.
Thus $4\id_D=2\iota\rho=\iota(2\id_{S/2})\rho=0$. By Freudenthal,
$4\id_{P^{21}(4)}=0$, hence $4\id_X=0$.
Since $H_{24}(X;\Z)=\Z/4$, the order of $\id_X$ is four.

The adjoint of $\id_X$ is the inclusion $\Sigma Z\to J(\Sigma Z)\simeq\Omega X$,
which also has order four.
By Grbi\'c and Wu \cite[Theorem~1.3(1)]{GW} with $p=r=t=2$,
the sixteenth power map on $J(\Sigma Z)$ is null on $J_4(\Sigma Z)$.
Since $J(\Sigma Z)$ has no cells outside $J_4(\Sigma Z)$ below dimension $115$,
it follows that $16\pi_{101}J(\Sigma Z)=0$.

Both $4$-cells of $C^2$ are cones on $\nu$ attached to the bottom cell;
gluing them along $\nu$ gives $\delta\colon S^4\to C^2$ of degrees $(1,-1)$
on the two $4$-cells. These degrees determine
$\delta$ since $\pi_4S=0$. Place the two copies of $C^2$ in
$\delta\sm\delta$ in positions $1,3$ and $2,4$ of $C^4$.
Suspending by $92$ gives $\varphi\colon S^{100}\to A^4$.
Since the bottom cell of $A^4$ has dimension $92$, Freudenthal
gives a unique unstable representative, which is a suspension.
We write a permutation $\tau$ of $\{1,\dots,n\}$ as $[\tau(1)\cdots \tau(n)]$.
It acts on an $n$-fold smash power by moving the factor in position
$\tau(i)$ to position $i$, and on maps out of that power by
precomposition. The permutation $\perm{2143}$ interchanges the copies
of $\delta$, and $\perm{3412}$ changes the sign of each. Both preserve the orientation
of the suspension coordinates, so both fix $\varphi$.

Let $L=[[[1,2],3],4]$ and $M=[[1,2],[3,4]]$ be Samelson products
of the inclusions $A\to JA$. Antisymmetry and Jacobi give
\[
 L\perm{2134}=-L,\qquad M=L-L\perm{1243},\qquad M\perm{3412}=-M .
\]
The commutator identities descend
from the product to the smash since the suspended product splits and
repeated inputs factor through reduced diagonals. Since $\perm{2143}$
fixes $\varphi$, $L\perm{1243}\varphi=L\perm{2134}\varphi=-L\varphi$, so
$M\varphi=2L\varphi$. Since $\perm{3412}$ fixes $\varphi$,
$M\varphi=-M\varphi$, hence $4L\varphi=2M\varphi=0$.

In Milnor's free simplicial group model for $J$
\cite[Theorem~2.1.1]{AWW}, the kernel $N$ of $J(q)$ contains $JA$.
The mixed Samelson product $L'\colon\Sigma Z\sm A^3\to J(\Sigma Z)$, with $j$ on
the last three factors, takes values in $N$. Put $R=P^{101}(4)$.
Smashing $\varphi$ with $D$ in the first factor and applying
Freudenthal gives $\Phi\colon R\to\Sigma Z\sm A^3$. Since $4L\varphi=0$,
we can extend $L\varphi$ to $\lambda\colon R\to JA$.
The maps $L'\Phi$ and $J(j)\lambda$ agree on the bottom sphere of $R$.
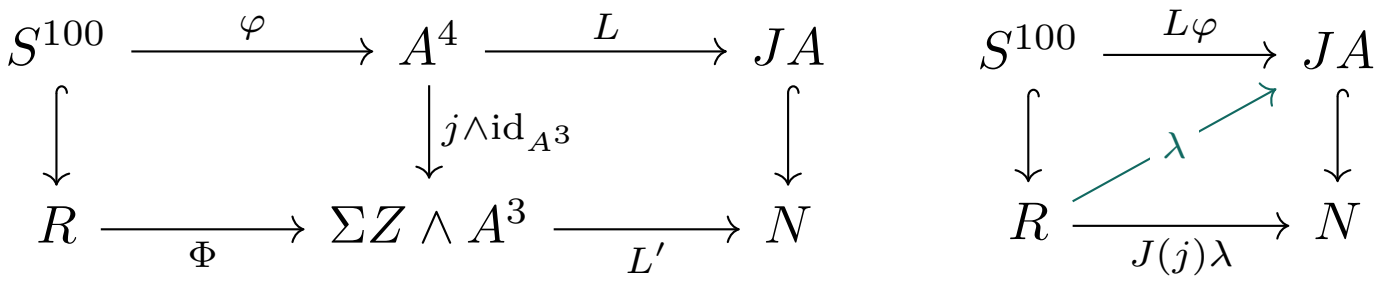
\[
\begin{tikzcd}[row sep=1.8em,column sep=3.3em]
 S^{100}\ar[r,"\varphi"]\ar[d,hook] & A^4\ar[r,"L"]\ar[d,"j\sm\id_{A^3}"] &
 JA\ar[d,hook]\\
 R\ar[r,"\Phi"'] & \Sigma Z\sm A^3\ar[r,"L'"'] & N
\end{tikzcd}
\qquad
\begin{tikzcd}[row sep=1.8em,column sep=3.3em]
 S^{100}\ar[d,hook]\ar[r,"L\varphi"] & JA\ar[d,hook]\\
 R\ar[ur,plane,"\lambda" description]\ar[r,"J(j)\lambda"'] & N
\end{tikzcd}
\]
For the pinch $\kappa\colon R\to S^{101}$, exactness of the Puppe sequence
\[
 \pi_{101}N\xrightarrow{\kappa^*}[R,N]\longrightarrow\pi_{100}N
\]
gives a class $\widetilde x$ with $\kappa^*\widetilde x=L'\Phi-J(j)\lambda$.
We use the same notation for its image in $\pi_{101}J(\Sigma Z)$.
Then $J(q)\widetilde x\simeq *$. Let $x\in\pi_{102}X$ be its adjoint.

\clearpage
\section{Two James projections}\label{jamessec}
Suppose $8x=0$. Then $\widetilde x$ extends to a map
$f\colon P=P^{102}(8)\to J(\Sigma Z)$. We derive a contradiction in \S\ref{diffsec}.
The James--Hopf map $H_2$ lists pairs $(i,j)$ with $i<j$ in lexicographic order
\cite[Definition~3.1.1]{AWW}.

Set $W=\Sigma Z\sm\Sigma A\simeq_{\rm st}\Sigma^{47}(D\sm C^2)$ and define
\[
  g\colon P\xrightarrow{f}J(\Sigma Z)\xrightarrow{H_2}J(\Sigma Z\sm\Sigma Z)
    \xrightarrow{J(1\sm q)}J(\Sigma Z\sm\Sigma A)=JW .
\]
In the stable category, the James splitting gives
$JW\simeq\bigvee_{n\ge 1}W^n$ (see~\cite{James}).
Write $r_n$ for the projection onto the $n$th summand.
Then $r_n=r_1H_n$, where $r_1$ projects $J(W^n)$ onto its
first summand. The first two projections of $g$ are
\[
      \alpha=r_1g\colon P\longrightarrow W,\qquad
      w=r_2g\colon P\longrightarrow W^2 .
\]
For a suspension of $D\sm C^2$ or $(S/2)\sm C^2$, let $e_{ij}$
($i,j\in\{0,1\}$) be the mod-two class of the bottom Moore cell times the cells
of dimensions $4i$ and $4j$ in the two factors~$C$. Let $w_{12}$ be the
coefficient of $e_{11}\otimes e_{00}$ in the mod-two image of the top class
of $P$ under~$w$.

\begin{lemma}\label{coefficient}
The coefficient $w_{12}$ is one.
\end{lemma}
\begin{proof}
For any $f\colon P\to J(\Sigma Z)$, $w_{12}$ equals, modulo two, the coefficient of
$\word{ccab}$ in the image of the bottom generator of $P$ under $f_*$
\cite[\S1]{Calc}. We use $\kappa^*\widetilde x=L'\Phi-J(j)\lambda$. The
second term factors through $JA$ and contributes no $\word b$. In $\Phi$,
upper cells in the $C$-factors $3,4$ of $C^4$ give $\word{bacc}$ once.
Since $\word b$ comes only from input~$1$, only monomials with input~$1$
last contribute to $\word{ccab}$; in the commutator expansion this is only
$\perm{4321}$, which sends $\word{bacc}$ to $\word{ccab}$.
\end{proof}

We work at the prime two. Write
$E_2^{s,t}(V)=\Ext_{\A}^{s,t}(H^*V,\F)$ for the Adams term in
stem $t-s$, using reduced cohomology. Put $H=H\F$ and
$I=\fib(S\to H)$; a stable map to $V$ lies in $F^s$ if it lifts to
$I^s\sm V$.

\begin{figure}[!hb]
\centering
\begin{tikzpicture}[x=5.75mm,y=4.6mm,font=\scriptsize,every node/.style={inner sep=.65pt},line cap=round]
\draw[black!18,line width=.27pt] (40,-0.5)--(40,8.5);
\node[below=1.6pt] at (40,-0.5) {$40$};
\draw[black!18,line width=.27pt] (41,-0.5)--(41,8.5);
\node[below=1.6pt] at (41,-0.5) {$41$};
\draw[black!18,line width=.27pt] (42,-0.5)--(42,8.5);
\node[below=1.6pt] at (42,-0.5) {$42$};
\draw[black!18,line width=.27pt] (43,-0.5)--(43,8.5);
\node[below=1.6pt] at (43,-0.5) {$43$};
\draw[black!18,line width=.27pt] (44,-0.5)--(44,8.5);
\node[below=1.6pt] at (44,-0.5) {$44$};
\draw[black!18,line width=.27pt] (45,-0.5)--(45,8.5);
\node[below=1.6pt] at (45,-0.5) {$45$};
\draw[black!18,line width=.27pt] (46,-0.5)--(46,8.5);
\node[below=1.6pt] at (46,-0.5) {$46$};
\draw[black!18,line width=.27pt] (47,-0.5)--(47,8.5);
\node[below=1.6pt] at (47,-0.5) {$47$};
\draw[black!18,line width=.27pt] (48,-0.5)--(48,8.5);
\node[below=1.6pt] at (48,-0.5) {$48$};
\draw[black!18,line width=.27pt] (49,-0.5)--(49,8.5);
\node[below=1.6pt] at (49,-0.5) {$49$};
\draw[black!18,line width=.27pt] (50,-0.5)--(50,8.5);
\node[below=1.6pt] at (50,-0.5) {$50$};
\draw[black!18,line width=.27pt] (51,-0.5)--(51,8.5);
\node[below=1.6pt] at (51,-0.5) {$51$};
\draw[black!18,line width=.27pt] (52,-0.5)--(52,8.5);
\node[below=1.6pt] at (52,-0.5) {$52$};
\draw[black!18,line width=.27pt] (53,-0.5)--(53,8.5);
\node[below=1.6pt] at (53,-0.5) {$53$};
\draw[black!18,line width=.27pt] (54,-0.5)--(54,8.5);
\node[below=1.6pt] at (54,-0.5) {$54$};
\draw[black!18,line width=.27pt] (55,-0.5)--(55,8.5);
\node[below=1.6pt] at (55,-0.5) {$55$};
\draw[black!18,line width=.27pt] (39.5,0)--(55.5,0);
\node[left=2.4pt] at (39.5,0) {$0$};
\draw[black!18,line width=.27pt] (39.5,1)--(55.5,1);
\node[left=2.4pt] at (39.5,1) {$1$};
\draw[black!18,line width=.27pt] (39.5,2)--(55.5,2);
\node[left=2.4pt] at (39.5,2) {$2$};
\draw[black!18,line width=.27pt] (39.5,3)--(55.5,3);
\node[left=2.4pt] at (39.5,3) {$3$};
\draw[black!18,line width=.27pt] (39.5,4)--(55.5,4);
\node[left=2.4pt] at (39.5,4) {$4$};
\draw[black!18,line width=.27pt] (39.5,5)--(55.5,5);
\node[left=2.4pt] at (39.5,5) {$5$};
\draw[black!18,line width=.27pt] (39.5,6)--(55.5,6);
\node[left=2.4pt] at (39.5,6) {$6$};
\draw[black!18,line width=.27pt] (39.5,7)--(55.5,7);
\node[left=2.4pt] at (39.5,7) {$7$};
\draw[black!18,line width=.27pt] (39.5,8)--(55.5,8);
\node[left=2.4pt] at (39.5,8) {$8$};
\draw[black!65,line width=.42pt] (39.5,-0.5) rectangle (55.5,8.5);
\node[above=1pt] at (39.18,8.5) {$s$};
\node[right=2pt] at (55.5,-0.79) {$t-s$};
\draw[black!49,densely dashed,line width=.46pt] (45.5,-.35) rectangle (55.35,3.5);
\draw[line width=.5pt] (39.84,4)--(39.84,5);
\draw[line width=.5pt] (39.84,4)--(41,5);
\draw[line width=.5pt] (39.84,5)--(39.84,6);
\draw[line width=.5pt] (40.16,6)--(41,7);
\draw[line width=.5pt] (41,3)--(41,4);
\draw[line width=.5pt] (41,4)--(41,5);
\draw[line width=.5pt] (41,7)--(42,8);
\draw[line width=.5pt] (42,6)--(42,7);
\draw[line width=.5pt] (42,6)--(45,7);
\draw[line width=.5pt] (42,7)--(42,8);
\draw[line width=.5pt] (44,4)--(44,5);
\draw[line width=.5pt] (44,4)--(44.84,5);
\draw[line width=.5pt] (44,4)--(47,5);
\draw[line width=.5pt] (44,5)--(44,6);
\draw[line width=.5pt] (44,5)--(47,6);
\draw[line width=.5pt] (45,3)--(45,4);
\draw[line width=.5pt] (45.16,5)--(45,6);
\draw[line width=.5pt] (45.16,5)--(46,6);
\draw[line width=.5pt] (45.16,5)--(48,6);
\draw[line width=.5pt] (45,6)--(45,7);
\draw[line width=.5pt] (45,6)--(48.16,7);
\draw[line width=.5pt] (46,6)--(47,7);
\draw[line width=.5pt] (46,7)--(46.84,8);
\draw[line width=.5pt] (47,5)--(47,6);
\draw[line width=.5pt] (48,5)--(48,6);
\draw[line width=.5pt] (48,5)--(49,6);
\draw[line width=.5pt] (48,5)--(51,6);
\draw[line width=.5pt] (48,6)--(48.16,7);
\draw[line width=.5pt] (48,6)--(51,7);
\draw[line width=.5pt] (47.84,7)--(48,8);
\draw[line width=.5pt] (47.84,7)--(51,8);
\draw[line width=.5pt] (49,5)--(49,6);
\draw[line width=.5pt] (49,5)--(52,6);
\draw[line width=.5pt] (50,4)--(53,5);
\draw[line width=.5pt] (50,6)--(53,7);
\draw[line width=.5pt] (51,5)--(51,6);
\draw[line width=.5pt] (51,5)--(52,6);
\draw[line width=.5pt] (51,6)--(51,7);
\draw[line width=.5pt] (54,6)--(55,7);
\fill (39.84,4) circle (1.63pt);
\fill (40.16,4) circle (1.63pt);
\fill (39.84,5) circle (1.63pt);
\fill (40.16,5) circle (1.63pt);
\fill (39.84,6) circle (1.63pt);
\fill (40.16,6) circle (1.63pt);
\fill (40,8) circle (1.63pt);
\fill (41,3) circle (1.63pt);
\fill (41,4) circle (1.63pt);
\fill (41,5) circle (1.63pt);
\fill (41,7) circle (1.63pt);
\fill (42,6) circle (1.63pt);
\fill (42,7) circle (1.63pt);
\fill (42,8) circle (1.63pt);
\fill (44,4) circle (1.63pt);
\fill (44,5) circle (1.63pt);
\fill (44,6) circle (1.63pt);
\fill (45,3) circle (1.63pt);
\fill (45,4) circle (1.63pt);
\fill (44.84,5) circle (1.63pt);
\fill (45.16,5) circle (1.63pt);
\fill (45,6) circle (1.63pt);
\fill (45,7) circle (1.63pt);
\fill (46,6) circle (1.63pt);
\fill (46,7) circle (1.63pt);
\fill (46,8) circle (1.63pt);
\fill (47,5) circle (1.63pt);
\fill (47,6) circle (1.63pt);
\fill (47,7) circle (1.63pt);
\fill (46.84,8) circle (1.63pt);
\fill (47.16,8) circle (1.63pt);
\fill (48,4) circle (1.63pt);
\fill (48,5) circle (1.63pt);
\fill (48,6) circle (1.63pt);
\fill (47.84,7) circle (1.63pt);
\fill (48.16,7) circle (1.63pt);
\fill (48,8) circle (1.63pt);
\fill (49,5) circle (1.63pt);
\fill (49,6) circle (1.63pt);
\fill (50,4) circle (1.63pt);
\fill (50,6) circle (1.63pt);
\fill (51,5) circle (1.63pt);
\fill (51,6) circle (1.63pt);
\fill (51,7) circle (1.63pt);
\fill (51,8) circle (1.63pt);
\fill (52,5) circle (1.63pt);
\fill (52,6) circle (1.63pt);
\fill (52,8) circle (1.63pt);
\fill (53,5) circle (1.63pt);
\fill (53,7) circle (1.63pt);
\fill (54,6) circle (1.63pt);
\fill (54,8) circle (1.63pt);
\fill (55,7) circle (1.63pt);
\node[below left=1.3pt,fill=white] at (45,3) {$h_4^3$};
\end{tikzpicture}
\caption{The stable Adams $E_2$-page of the sphere spectrum. The box is the range used in
Lemma~\ref{gap}. Lines show $h_0,h_1,h_2$ products~\cite[2.3--2.4]{Baer}.}\label{fig:gap}
\end{figure}
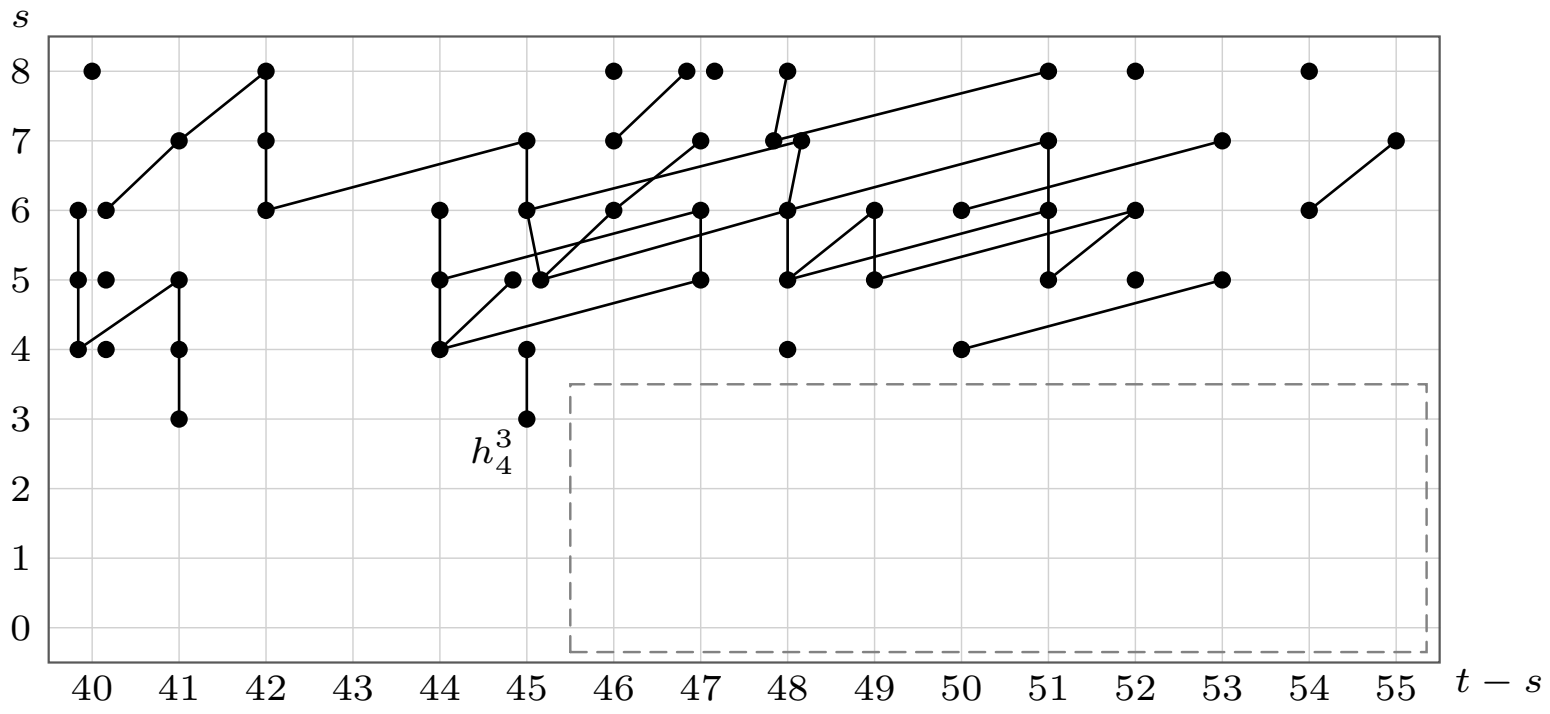

\begin{lemma}\label{gap}
$\alpha\in F^4[P,W]$.
\end{lemma}
\begin{proof}
Under the identification $[P,W]\cong\pi_{102}((S/8)\sm W)$,
the pinch $S/8\to S^1$ corresponds to restriction to the bottom
sphere of $P$. On that sphere $(q\sm1)\alpha=r_2J(q)f$ vanishes
because $J(q)\widetilde x\simeq *$. The projection onto the unique
$57$-cell factors through this pinch and $q\sm1$ on $W$.
Thus $\alpha$ lifts to the $56$-skeleton of $(S/8)\sm W$.

A cell of degree $j$ in this skeleton contributes the sphere stem
$102-j$, with $47\le j\le56$. By Figure~\ref{fig:gap} and
\cite[\S2]{Calc},
\[
       E_2^{s,s+k}(S)=0\qquad (46\leq k\leq 55,\quad 0\leq s\leq3).
\]
The long exact sequences in $\Ext$ give the same vanishing in
stem $102$ for the skeleton. Convergence of the Adams spectral
sequence \cite[Theorem~2.1.1(b)]{Rav} gives the result.
\end{proof}

\clearpage
\section{From the James splitting to the transfer}\label{transfersec}
Write $\mathcal Q=\Omega^\infty\Sigma^\infty$ and $\D V=(V^2)_{hC_2}$, where
$C_2$ interchanges the factors. Let $i_V\colon V^2\to\D V$ be the inclusion of the fiber over a point
of $BC_2$. For $e,e'\in H_*(V;\F)$ write $ee'=i_{V*}(e\otimes e')$; then $ee'=e'e$ and
$e^2=Q^{|e|}e$, where $Q^i$ are the Dyer--Lashof operations. For the stabilization $E\colon JW\to\mathcal Q W$, the James and
Snaith splittings give the commutative square \cite[Corollary~8.4]{CMT}
\[
\begin{tikzcd}[row sep=1.15em,column sep=3.6em]
 \Sigma^\infty JW\ar[r,"\Sigma^\infty E"]\ar[d,"r_2"'] &
     \Sigma^\infty\mathcal Q W\ar[d,"\mathrm{pr}_2"]\\
 W^2\ar[r,"i_W"'] & \D W .
\end{tikzcd}
\]
Since the first cells of $JW$ outside $J_2W$ have dimension $141$,
$g$ factors through $J_2W$. There $r_2$ is the quotient by $W$.

\begin{lemma}\label{good}
$i_Ww\in F^3$.
\end{lemma}
\begin{proof}
By the square, it suffices to show that $\Sigma^\infty(Eg)$ has
filtration at least three. The stable adjoint of $Eg$ is $\alpha$,
which has filtration at least four by Lemma~\ref{gap}.

For a spectrum $V$ concentrated in degrees at least $47$, put
$B=\Omega^\infty V$ and form the homotopy pullback
\[
\begin{tikzcd}[row sep=1.1em,column sep=3em]
 \mathcal E(V)\ar[r]\ar[d] & \Sigma^\infty B\ar[d,"\epsilon"]\\
 I\sm V\ar[r] & V .
\end{tikzcd}
\]
Write $K(V)=\fib(\epsilon)$.
\begin{claim}
Let $V\to V'$ be a map of such spectra that induces zero on
$H_*(-;\F)$. Then $\mathcal E(V)\to\mathcal E(V')$ is zero on
$H_i(-;\F)$ for all $i\le102$.
\end{claim}

The unit is a section of the infinite loop map $\mathcal Q B\to B$.
Multiplication gives a natural equivalence
$\mathcal Q B\simeq B\times\Omega^\infty K(V)$. By Freudenthal,
$K(V)$ vanishes below degree $92$. Through degree $102$ the product
and Snaith splittings give
\[
 K(V)\simeq\Sigma^\infty\Omega^\infty K(V)
 \simeq\Sigma^\infty(\mathcal Q B/B)\simeq\D B\simeq\D V .
\]
The mixed smash product starts in degree at least $139$ and the
cubic summand in degree at least $141$. The outer equivalences
are induced by the counit. Extension of scalars to $H$-modules
preserves smash products and homotopy orbits, so $\D$ preserves
maps inducing zero on homology.

Multiplication splits $H\to H\sm H$, so $H\sm I\to H$ is null.
After smashing the pullback with $H$, a fixed nullhomotopy of this
map gives a natural splitting
$H\sm\mathcal E(V)\simeq H\sm(K(V)\vee(I\sm V))$.
This proves the claim.

Choose a lift $\alpha_4$ of $\alpha$ to $I^4\sm W$ and let $\alpha_3$
be its projection to $I^3\sm W$. The pair
$(\Sigma^\infty\operatorname{adj}(\alpha_3),\alpha_4)$ maps $P$ to
the first term of
\[
 \mathcal E(I^3\sm W)\longrightarrow \mathcal E(I^2\sm W)
 \longrightarrow\mathcal E(I\sm W)\longrightarrow\mathcal E(W).
\]
The composite into $\Sigma^\infty\mathcal Q W$ is $\Sigma^\infty(Eg)$.
Each arrow induces zero on homology through degree $102$, even
after smashing with $I^j$ for $j\ge0$. Since $\dim P=102$ and
homology detects maps $P\to H\sm V$, each arrow gives a lift
by one stage in the Adams tower. Hence $\Sigma^\infty(Eg)$ has
filtration at least three.
\end{proof}

We now use a standard truncation of the Adams resolution. Passing to the
third stage of the $H$-nilpotent completion kills classes of Adams filtration
at least three while retaining enough information to detect the
differential $d_2$.
Let $T=\cof(I^3\to S)$ and $\pt_*V=\pi_*(T\sm V)$. The kernel of
$\pi_*V\to\pt_*V$ is $F^3$. Multiplication by two vanishes on each
of the three successive $H$-module quotients of $T$, so $8\id_T=0$.
As in Lemma~\ref{gap}, regard $w$ as a class in
$\pi_{102}((S/8)\sm W^2)$. Since $8\id_T=0$, $T\sm(S/8)\simeq T\vee\Sigma T$;
projecting onto $T$ gives $\bar w\in\pt_{102}W^2$. This class satisfies
$\bar w_{12}=1$ under $T\to H$ and $i_W\bar w=0$ by
Lemmas~\ref{coefficient} and~\ref{good}.

Smash the sign cofibration $(C_2)_+\to S^0\to S^\sigma$ with $W^2$
and take homotopy orbits. Since $(\Sigma W)^2=S^{1+\sigma}\sm W^2$,
we obtain the exact sequence
\[
 \pt_{104}\D(\Sigma W)\xrightarrow{\tr}\pt_{102}W^2
               \xrightarrow{i_W}\pt_{102}\D W .
\]
Thus $\bar w$ comes from the transfer.

\clearpage
\section{The Adams differential}\label{diffsec}
Choose a preimage of $\bar w$ under the transfer. Applying
$\rho\colon D\to S/2$ to the Moore factor gives
\[
  v\in\pt_{104}\D U,\qquad U=\Sigma^{48}((S/2)\sm C^2).
\]
Since $v$ is defined modulo $F^3$, the boundary of its mod-two image
in $\pi_{103}(I\sm\D U)$ lifts to $I^3\sm\D U$; hence $d_2$ vanishes on
this image.

The transfer sends $ee'$ to $e\otimes e'+e'\otimes e$, and only $e_{00}e_{11}$
contributes $e_{11}\otimes e_{00}$. Since $\rho$ preserves the bottom cell, the
$e_{00}e_{11}$-coefficient of $v$ is $\bar w_{12}=1$.

The calculation of the filtration-zero line \cite[\S3]{Calc} gives
\[
 E_2^{0,104}(\D U)=\F\{\xi,\zeta\},\qquad
 \xi=e_{00}e_{11}+e_{10}e_{01},\qquad \zeta=e_{10}^2+e_{01}^2 .
\]
Hence the mod-two image of $v$ is $\xi$ or $\xi+\zeta$.

\begin{prop}\label{diff}
We have $d_2(\xi)=h_2^2Q^{49}e_{00}\ne0$.
\end{prop}
\begin{proof}
Let $U_0=\Sigma^{48}C^2\subset U$ and $i\colon S\to C$ be the
bottom inclusion. Writing $1$ for $i$ and juxtaposition for the
smash product, define $\psi_1,\psi_2\colon\Sigma^{96}C^2\to U_0^2\to\D U_0$ by
\[
              \psi_1(z,w)=(zw,11),\qquad \psi_2(z,w)=(z1,1w).
\]
On the first axis $1_C\sm i\colon C\to C^2$ the maps agree; on the
second, $i\sm 1_C$, they differ by
interchange of the two factors of $U_0^2$. The constant homotopy on
the first axis and the interchange homotopy on the second extend
$\psi_1-\psi_2$ over the cofiber of $(1_C\sm i,i\sm 1_C)\colon C\vee C\to C^2$,
giving a map
\[
 \Sigma^{96}\cof(C\vee C\to C^2)
      \simeq S^{97}\cup_{\nu^2}e^{104}\longrightarrow\D U_0\longrightarrow\D U .
\]
To see the equivalence, collapse the first axis. The remaining map is
$C\to S^4\to\Sigma^4 C$, the pinch followed by the bottom inclusion.
The cofiber sequence of this composite has connecting map
$S^8\xrightarrow{\nu}S^5\xrightarrow{\nu}S^2$ up to sign.

The formulas for $\psi_1$ and $\psi_2$ show that the top cell maps to $\xi$.
On bottom cells, $C\vee C\to C^2$ restricts to the fold
$S\vee S\to S$. After suspension, its cofiber $S^{97}$ maps to
$\D S^{48}$ by the difference of the two homotopies.
The interchange path runs once around $\RP^1\subset BC_2$.
Since the block swap lies in $SO(96)$, a rotation closes the path
over the vertex. After collapsing the fiber over that vertex,
the map has odd degree on the Thom cell over the one-cell.
It therefore represents $Q^{49}e_{00}$ in homology.

Since $\nu^2$ has Adams filtration two, the cohomology of the
two-cell spectrum splits over $\A$. On the bottom sphere, $h_2^2$
detects $\nu^2$ \cite[Table~A3.3, stem~6]{Rav}. The attachment kills $\nu^2$,
so a differential must hit the bottom-cell class $h_2^2$.
The only possibility is $d_2$ from the top cell.
Naturality gives $d_2(\xi)=h_2^2Q^{49}e_{00}$. The target is nonzero in
$E_2^{2,105}(\D U)$ by \cite[\S\S4--5]{Calc}.
\end{proof}

\begin{proof}[Proof of the theorem]
By \S\ref{classsec}, $\ord(\id_X)=4$ and $16\pi_{102}X=0$. The smash
square of $\Sigma^{48}\delta$ followed by $U_0^2\to\D U$ realizes $\zeta$, so
$d_2(\zeta)=0$ and $d_2(\xi+\zeta)=d_2(\xi)\ne0$ by Proposition~\ref{diff}.
Hence $8x\ne0$, and $x$ has order sixteen.
\end{proof}

\begin{figure}[!hb]
\centering
\begin{tikzpicture}[x=11.1mm,y=8.9mm,font=\scriptsize,every node/.style={inner sep=.65pt},line cap=round]
\draw[black!18,line width=.27pt] (0,-0.5)--(0,3.5);
\node[below=1.6pt] at (0,-0.5) {$96$};
\draw[black!18,line width=.27pt] (1,-0.5)--(1,3.5);
\node[below=1.6pt] at (1,-0.5) {$97$};
\draw[black!18,line width=.27pt] (2,-0.5)--(2,3.5);
\node[below=1.6pt] at (2,-0.5) {$98$};
\draw[black!18,line width=.27pt] (3,-0.5)--(3,3.5);
\node[below=1.6pt] at (3,-0.5) {$99$};
\draw[black!18,line width=.27pt] (4,-0.5)--(4,3.5);
\node[below=1.6pt] at (4,-0.5) {$100$};
\draw[black!18,line width=.27pt] (5,-0.5)--(5,3.5);
\node[below=1.6pt] at (5,-0.5) {$101$};
\draw[black!18,line width=.27pt] (6,-0.5)--(6,3.5);
\node[below=1.6pt] at (6,-0.5) {$102$};
\draw[black!18,line width=.27pt] (7,-0.5)--(7,3.5);
\node[below=1.6pt] at (7,-0.5) {$103$};
\draw[black!18,line width=.27pt] (8,-0.5)--(8,3.5);
\node[below=1.6pt] at (8,-0.5) {$104$};
\draw[black!18,line width=.27pt] (9,-0.5)--(9,3.5);
\node[below=1.6pt] at (9,-0.5) {$105$};
\draw[black!18,line width=.27pt] (10,-0.5)--(10,3.5);
\node[below=1.6pt] at (10,-0.5) {$106$};
\draw[black!18,line width=.27pt] (-0.5,0)--(10.5,0);
\node[left=2.4pt] at (-0.5,0) {$0$};
\draw[black!18,line width=.27pt] (-0.5,1)--(10.5,1);
\node[left=2.4pt] at (-0.5,1) {$1$};
\draw[black!18,line width=.27pt] (-0.5,2)--(10.5,2);
\node[left=2.4pt] at (-0.5,2) {$2$};
\draw[black!18,line width=.27pt] (-0.5,3)--(10.5,3);
\node[left=2.4pt] at (-0.5,3) {$3$};
\draw[black!65,line width=.42pt] (-0.5,-0.5) rectangle (10.5,3.5);
\node[above=1pt] at (-0.8200000000000001,3.5) {$s$};
\node[right=2pt] at (10.5,-0.79) {$t-s$};
\draw[line width=.5pt] (1,0)--(1.865,1);
\draw[line width=.5pt] (1,0)--(4,1);
\draw[line width=.5pt] (2.135,1)--(3,2);
\draw[line width=.5pt] (3,2)--(4,3);
\draw[line width=.5pt] (4,1)--(6.5925,2);
\draw[line width=.5pt] (4,2)--(4,3);
\draw[line width=.5pt] (7,0)--(7.865,1);
\draw[line width=.5pt] (7,1)--(6.7555,2);
\draw[line width=.5pt] (7,1)--(7.7555,2);
\draw[line width=.5pt] (6.9185,2)--(7.73,3);
\draw[line width=.5pt] (7.0815,2)--(7.73,3);
\draw[line width=.5pt] (7.865,0)--(8.135,1);
\draw[line width=.5pt] (7.865,0)--(9.27,1);
\draw[line width=.5pt] (7.865,1)--(9,2);
\draw[line width=.5pt] (8.135,1)--(7.9185,2);
\draw[line width=.5pt] (7.7555,2)--(8.7555,3);
\draw[line width=.5pt] (8.0815,2)--(7.73,3);
\draw[line width=.5pt] (8.865,0)--(9.27,1);
\draw[line width=.5pt] (9.135,0)--(10.2445,1);
\draw[line width=.5pt] (8.73,1)--(9,2);
\fill (0,0) circle (1.73pt);
\fill (1,0) circle (1.73pt);
\fill (1.865,1) circle (1.73pt);
\fill (2.135,1) circle (1.73pt);
\fill (3,0) circle (1.73pt);
\fill (3,2) circle (1.73pt);
\fill (4,0) circle (1.73pt);
\fill (4,1) circle (1.73pt);
\fill (4,2) circle (1.73pt);
\fill (4,3) circle (1.73pt);
\fill (4.865,0) circle (1.73pt);
\fill (5.135,0) circle (1.73pt);
\fill (4.73,1) circle (1.73pt);
\fill (5,1) circle (1.73pt);
\fill (5.27,1) circle (1.73pt);
\fill (5.674,1) circle (1.73pt);
\fill (5.837,1) circle (1.73pt);
\fill (6,1) circle (1.73pt);
\fill (6.163,1) circle (1.73pt);
\fill (6.326,1) circle (1.73pt);
\fill (7,0) circle (1.73pt);
\fill (7,1) circle (1.73pt);
\fill (6.5925,2) circle (1.73pt);
\fill (6.7555,2) circle (1.73pt);
\fill (6.9185,2) circle (1.73pt);
\fill (7.0815,2) circle (1.73pt);
\fill (7.2445,2) circle (1.73pt);
\fill (7.4075,2) circle (1.73pt);
\fill (7.865,0) circle (1.73pt);
\fill (8.135,0) circle (1.73pt);
\fill (7.865,1) circle (1.73pt);
\fill (8.135,1) circle (1.73pt);
\fill (7.7555,2) circle (1.73pt);
\fill (7.9185,2) circle (1.73pt);
\fill (8.0815,2) circle (1.73pt);
\fill (8.2445,2) circle (1.73pt);
\fill (7.73,3) circle (1.73pt);
\fill (8,3) circle (1.73pt);
\fill (8.27,3) circle (1.73pt);
\fill (8.865,0) circle (1.73pt);
\fill (9.135,0) circle (1.73pt);
\fill (8.73,1) circle (1.73pt);
\fill (9,1) circle (1.73pt);
\fill (9.27,1) circle (1.73pt);
\fill (9,2) circle (1.73pt);
\fill (8.7555,3) circle (1.73pt);
\fill (8.9185,3) circle (1.73pt);
\fill (9.0815,3) circle (1.73pt);
\fill (9.2445,3) circle (1.73pt);
\fill (9.5925,1) circle (1.73pt);
\fill (9.7555,1) circle (1.73pt);
\fill (9.9185,1) circle (1.73pt);
\fill (10.0815,1) circle (1.73pt);
\fill (10.2445,1) circle (1.73pt);
\fill (10.4075,1) circle (1.73pt);
\fill (9.865,2) circle (1.73pt);
\fill (10.135,2) circle (1.73pt);
\draw[diff,line width=.9pt,-{Stealth[length=4.6pt,width=4pt]},preaction={draw=white,line width=2.3pt,-},shorten <=2.5pt,shorten >=2.4pt] (7.865,0)--(6.5925,2);
\node[text=diff,fill=white] at (7.5,1.08) {$d_2$};
\node[above left=1pt,fill=white] at (1,0) {$Q^{49}e_{00}$};
\node[left=4pt,fill=white] at (7.865,0) {$\xi$};
\node[right=4pt,fill=white] at (8.135,0) {$\zeta$};
\end{tikzpicture}
\caption{The Adams $E_2$-page of $\D U$ with selected $h_i$ products.
Proposition~\ref{diff} gives the arrow to $h_2^2Q^{49}e_{00}$, the leftmost
of the six dots at $(103,2)$ \cite[\S6]{Calc}.}\label{fig:square}
\end{figure}
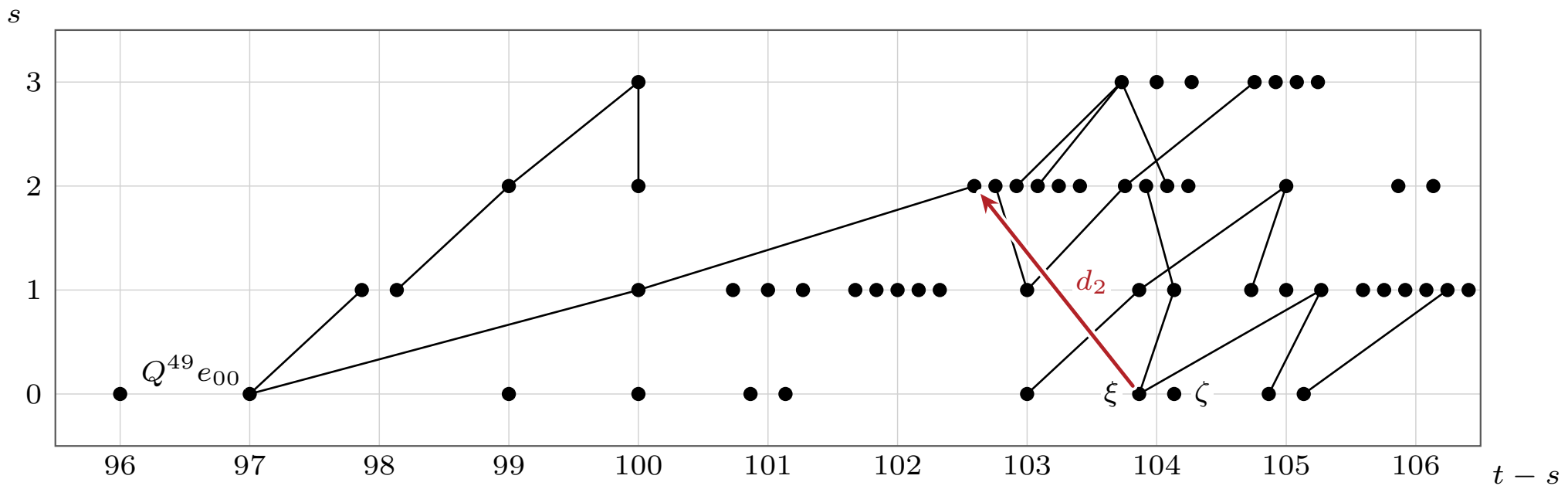

\clearpage
\section{Cohen's program}\label{program}

For a connected space $Z$, Cohen studied how the order of the inclusion
$J_n(\Sigma Z)\to J(\Sigma Z)$ varies with $n$. He expected the
configuration space filtration of $\Omega^2\Sigma^2 Z$ to yield
additional relations that would imply the strong form of Barratt's
conjecture \cite{Wu,Selick}.

\subsection*{The fourth James stage}
In $J(\Sigma Z)\simeq\Omega\Sigma^2 Z$, an iterated commutator
with a repeated variable factors through the reduced diagonal of $\Sigma Z$
and is therefore null. Cohen imposed these relations in his groups
$K_n$ \cite{Cohen}. The word $x_1\cdots x_n$ represents the inclusion
$J_n(\Sigma Z)\to J(\Sigma Z)$. Deleting a variable corresponds to restriction to
$J_{n-1}(\Sigma Z)$ \cite[\S2]{GW}.

For $Z=P^{19}(4)\sm\HP^2$, the inclusion $\Sigma Z\to J(\Sigma Z)$
has order four by \S\ref{classsec}. Let $q_4\colon J_4(\Sigma Z)\to(\Sigma Z)^4$
be the quotient map and let $L_{\Sigma Z}=[[[1,2],3],4]$ and
$M_{\Sigma Z}=[[1,2],[3,4]]$ denote the Samelson products of four
copies of this inclusion.
By Grbi\'c and Wu \cite[Theorem~1.3]{GW}, the eighth power map
$\Power_8$ on $J(\Sigma Z)$ is null on $J_3(\Sigma Z)$, and
\begin{equation}\label{fourth}
 \Power_8|_{J_4(\Sigma Z)}\simeq\theta_4 q_4,\qquad
 \theta_4=2\sum_{\tau(1)=1} L_{\Sigma Z}[\tau]
          =2M_{\Sigma Z}\,\pairs .
\end{equation}
Here $\pairs=\perm{1234}+\perm{1324}+\perm{1423}$. For the last
equality, group the six terms by their second input. Multilinearity
gives $4L_{\Sigma Z}=4M_{\Sigma Z}=0$, so twice the sum in each pair equals twice the
difference. The Jacobi identity $L_{\Sigma Z}-L_{\Sigma Z}\perm{1243}=M_{\Sigma Z}$ gives the three
terms of $M_{\Sigma Z}\pairs$.
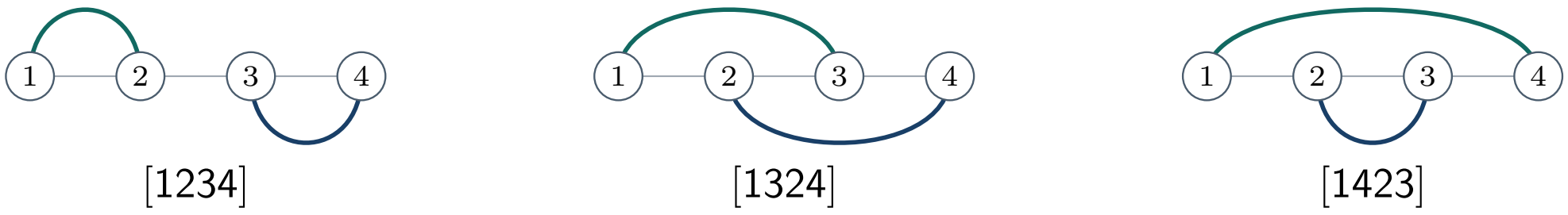
\[
\begin{tikzpicture}[x=1cm,y=1cm,line cap=round,
 every node/.style={inner sep=0pt}]
\draw[muted!55,line width=.38pt] (0.00,0)--(2.76,0);
\draw[plane,line width=1.05pt] (0.00,0) .. controls (0.00,0.74) and (0.92,0.74) .. (0.92,0);
\draw[links,line width=1.05pt] (1.84,0) .. controls (1.84,-0.74) and (2.76,-0.74) .. (2.76,0);
\node[circle,fill=white,draw=muted,line width=.44pt,minimum size=11.4pt,font=\scriptsize] at (0.00,0) {$1$};
\node[circle,fill=white,draw=muted,line width=.44pt,minimum size=11.4pt,font=\scriptsize] at (0.92,0) {$2$};
\node[circle,fill=white,draw=muted,line width=.44pt,minimum size=11.4pt,font=\scriptsize] at (1.84,0) {$3$};
\node[circle,fill=white,draw=muted,line width=.44pt,minimum size=11.4pt,font=\scriptsize] at (2.76,0) {$4$};
\node at (1.38,-.92) {$\perm{1234}$};
\draw[muted!55,line width=.38pt] (4.90,0)--(7.66,0);
\draw[plane,line width=1.05pt] (4.90,0) .. controls (4.90,0.74) and (6.74,0.74) .. (6.74,0);
\draw[links,line width=1.05pt] (5.82,0) .. controls (5.82,-0.74) and (7.66,-0.74) .. (7.66,0);
\node[circle,fill=white,draw=muted,line width=.44pt,minimum size=11.4pt,font=\scriptsize] at (4.90,0) {$1$};
\node[circle,fill=white,draw=muted,line width=.44pt,minimum size=11.4pt,font=\scriptsize] at (5.82,0) {$2$};
\node[circle,fill=white,draw=muted,line width=.44pt,minimum size=11.4pt,font=\scriptsize] at (6.74,0) {$3$};
\node[circle,fill=white,draw=muted,line width=.44pt,minimum size=11.4pt,font=\scriptsize] at (7.66,0) {$4$};
\node at (6.28,-.92) {$\perm{1324}$};
\draw[muted!55,line width=.38pt] (9.80,0)--(12.56,0);
\draw[plane,line width=1.05pt] (9.80,0) .. controls (9.80,0.74) and (12.56,0.74) .. (12.56,0);
\draw[links,line width=1.05pt] (10.72,0) .. controls (10.72,-0.74) and (11.64,-0.74) .. (11.64,0);
\node[circle,fill=white,draw=muted,line width=.44pt,minimum size=11.4pt,font=\scriptsize] at (9.80,0) {$1$};
\node[circle,fill=white,draw=muted,line width=.44pt,minimum size=11.4pt,font=\scriptsize] at (10.72,0) {$2$};
\node[circle,fill=white,draw=muted,line width=.44pt,minimum size=11.4pt,font=\scriptsize] at (11.64,0) {$3$};
\node[circle,fill=white,draw=muted,line width=.44pt,minimum size=11.4pt,font=\scriptsize] at (12.56,0) {$4$};
\node at (11.18,-.92) {$\perm{1423}$};
\end{tikzpicture}
\]
These are also the three disjoint pairings in the computation of
$w_{12}$ in Lemma~\ref{coefficient}. Terms with a repeated input
vanish by the reduced diagonal.

\subsection*{The extension problem}
For connected $Z$, the space of configurations in the plane labelled
by $Z$ is a model for the free $E_2$-algebra $\Omega^2\Sigma^2 Z$.
Cohen expected the relations among its operations to imply that
the obstruction vanishes first at weight $p^2$ and then at higher
powers of $p$. For $p=2$ this leads to the fourth filtration quotient.

Let $\CF_n$ consist of configurations of at most $n$ points, with
basepoint labels deleted. Write $q_4'\colon\CF_4\to\lay_4(Z)=\CF_4/\CF_3$
for the quotient map. In Milgram's model the evaluation
$\Sigma\Omega J(\Sigma Z)\to J(\Sigma Z)$ restricts to
$\ev_4\colon\Sigma\CF_4\to J_4(\Sigma Z)$ and induces $e_4$ on the quotients
\cite[Lemma~1.3 and \S4.1]{HW}. The problem is to extend $\theta_4$
over the cofiber of $e_4$.
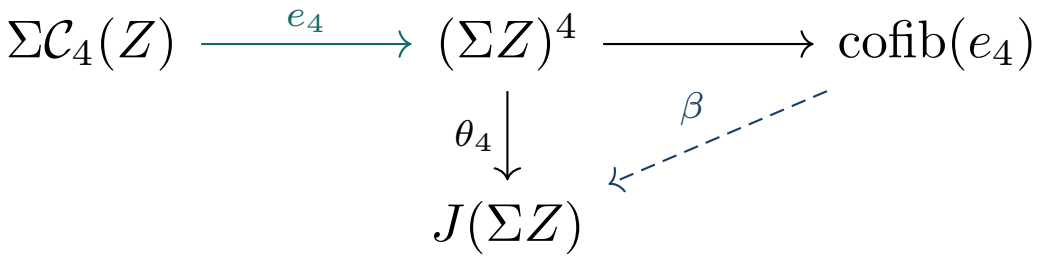
\[
\begin{tikzcd}[row sep=1.72em,column sep=3.9em]
 \Sigma\lay_4(Z)\ar[r,"e_4",plane]&
 (\Sigma Z)^4\ar[r]\ar[d,"\theta_4"']&
 \cof(e_4)\ar[dl,dashed,"\beta"',links]\\
 & J(\Sigma Z) &
\end{tikzcd}
\]
The extension exists if and only if $\theta_4e_4\simeq *$.
It would imply that the eighth power on $\Omega^2 X$ is null on
$\CF_4$. Indeed, pointwise multiplication of loops is homotopic to
concatenation, so the adjoint of the restricted power map is
$\Power_8\ev_4\simeq\theta_4e_4\Sigma q_4'$.

By the shuffle relation \cite[Corollary~4.3]{HW},
\[
  (\perm{1234}+\perm{2134}+\perm{3124}+\perm{4123})\,e_4\simeq * .
\]
After composition with $M_{\Sigma Z}$, the first two terms cancel by
antisymmetry. Reversing the first bracket in each of the last two
terms gives $M_{\Sigma Z}(\perm{1324}+\perm{1423})e_4\simeq *$. Thus the
obstruction reduces to
\begin{equation}\label{ob}
     \Obs_4=\theta_4e_4=2M_{\Sigma Z}e_4\colon
        \Sigma\lay_4(Z)\longrightarrow J(\Sigma Z) .
\end{equation}

\clearpage
\subsection*{Detection of the obstruction}
\enlargethispage{\baselineskip}
For a smash product with a Moore space, Cohen expected a secondary
operation to give the required nullhomotopy. He suggested that
higher Bocksteins might detect this operation in homology.

In Lemma~\ref{coefficient} the Bockstein calculation
\cite[\S1]{Calc} gives $w_{12}=1$ if $8x=0$. The transfer argument
and the differential in Proposition~\ref{diff} exclude this possibility.
The nonzero class $8x$ determines the value of $\Obs_4$ on a sphere.

\begin{prop}\label{cohenprop}
The map $\theta_4$ does not extend over $\cof(e_4)$.
The obstruction $\Obs_4$ has order two and $M_{\Sigma Z}e_4$ has order four.
The inclusion $\CF_4\to\Omega^2 X$ has order sixteen.
\end{prop}
\begin{proof}
The bottom cell of $Z$ has dimension $22$, so every cell outside
$\CF_4$ has dimension at least $5\cdot22=110$. The double adjoint
of $x$ therefore factors through a map $s\colon S^{100}\to\CF_4$.
Set $\gamma=q_4's$. The middle square commutes by the definition
of $e_4$, and the right square commutes by \eqref{fourth}.
\[
\begin{tikzcd}[row sep=2.25em,column sep=3.1em]
 S^{101}\ar[r,"\Sigma s"]\ar[d,equal]&
 \Sigma\CF_4\ar[r,"\ev_4"]\ar[d,"{\Sigma q_4'}"']&
 J_4(\Sigma Z)\ar[r,"\Power_8",diff]\ar[d,"q_4"']&
 J(\Sigma Z)\ar[d,equal]\\
 S^{101}\ar[r,"\Sigma\gamma"']&
 \Sigma\lay_4(Z)\ar[r,"e_4"',plane]&
 (\Sigma Z)^4\ar[r,"\theta_4"']&J(\Sigma Z)
\end{tikzcd}
\]
The composite $\ev_4\Sigma s$ represents $\widetilde x$ in $J(\Sigma Z)$.
Comparing the rows and using \S\ref{diffsec}, we obtain
\begin{equation}\label{detected}
        \Obs_4\circ\Sigma\gamma=8\widetilde x\ne0
                 \quad\text{in }\pi_{101}J(\Sigma Z) .
\end{equation}
Hence $\theta_4$ does not extend. Since $4M_{\Sigma Z}=0$, \eqref{ob} gives
the stated orders of $\Obs_4$ and $M_{\Sigma Z}e_4$.

As $\gamma=q_4's$, equation \eqref{detected} also gives
$\Obs_4\Sigma q_4'\not\simeq *$. By adjunction the eighth power
on $\Omega^2 X$ is therefore nontrivial on $\CF_4$. It is null on
$\CF_3$ by the corresponding statement for $J_3(\Sigma Z)$. The sixteenth
power is null on $J_4(\Sigma Z)$ by \S\ref{classsec}, hence on $\CF_4$.
\end{proof}

\begingroup
\linespread{1}\selectfont

\endgroup

\vspace{8pt}
\noindent\begin{minipage}{\linewidth}
\linespread{1}\footnotesize\raggedright
\newcommand{\authormail}[1]{\href{mailto:#1}{\nolinkurl{#1}}}
\textsc{Vasily Ionin} (\authormail{ionin.code@gmail.com})\\
Saint Petersburg Department of Steklov Mathematical Institute, 27 Fontanka, St. Petersburg, 191023, Russia

\medskip
\textsc{Artem Kuzminskiy} (\authormail{artem.kuzminskiy@yandex.ru}) and \textsc{Roman Mikhailov}\\
Saint Petersburg State University, 7--9 Universitetskaya Embankment, St. Petersburg, 199034, Russia

\medskip
\textsc{Artem Semidetnov} (\authormail{artemsemidetnov@gmail.com}, \authormail{Artem.Semidetnov@etu.unige.ch})\\
Universit\'e de Gen\`eve, Section de Math\'ematiques, Route de Drize 7, Villa Battelle, 1227 Carouge, Switzerland
\end{minipage}

\end{document}